\documentclass[11pt]{article}
\usepackage[margin=1in]{geometry}
\usepackage{amsmath,amssymb,amsthm,mathtools,amsfonts,float}
\usepackage[colorlinks=true,linkcolor=blue,citecolor=blue,urlcolor=blue]{hyperref}
\usepackage{authblk}
\usepackage[sort]{cite}
\usepackage{tikz}
\usetikzlibrary{backgrounds,fit,positioning}
\usepackage{graphicx}
\usepackage{amsmath}
\usepackage{mathrsfs}
\usepackage{empheq}

\usepackage{pgfplots}
\pgfplotsset{compat=1.17}

\allowdisplaybreaks
\numberwithin{equation}{section}

\newtheorem{theorem}{Theorem}
\newtheorem{lemma}[theorem]{Lemma}
\newtheorem{question}[theorem]{Problem}
\newtheorem{conj}[theorem]{Conjecture}
\newtheorem{corollary}[theorem]{Corollary}
\theoremstyle{definition}
\newtheorem{example}[theorem]{Example}

\newcommand{\Q}{\mathbb{Q}}
\newcommand{\R}{\mathbb{R}}
\newcommand{\Ccal}{\mathbb{C}}
\newcommand{\Z}{\mathbb{Z}}
\newcommand{\fall}[2]{(#1)_{#2}}
\newcommand{\ii}{\mathrm{i}}
\newcommand{\e}{\mathrm{e}}

\begin{document}

	\title{A complete characterization of chromatic roots}

\author{
Zhichao Qin\thanks{Email: zhichaoqin@foxmail.com.},
Meiqiao Zhang\thanks{Corresponding Author. Email:
								meiqiaozhang95@163.com.}
		\\
\small  School of Mathematical Sciences, Xiamen  University, China}		
	\date{}	
	\maketitle
	\vspace{-3em}
\begin{abstract}
A complex number is called a chromatic root if it is a zero of the chromatic polynomial of some graph. It is well known that every chromatic root is an algebraic integer and the set of all chromatic roots is dense in the complex plane. In 2008, Wallace raised the fundamental problem of characterizing all algebraic integers that are chromatic roots, which was also highlighted by Jackson in 2015 and has remained open, even when restricted to real algebraic integers. In this paper, we prove that an algebraic integer is a chromatic root if and only if it is a nonnegative integer or a noninteger algebraic integer whose real conjugates all exceed $32/27$. In particular, we settle several open problems by explicitly constructing graphs whose chromatic polynomials have certain desired nonreal roots. Our construction is based on replacing the edges incident with a fixed vertex of a complete graph by suitably chosen two-terminal graphs.
\end{abstract}

\smallskip
\noindent \textbf{Keywords:} chromatic roots, chromatic polynomial

\smallskip
\noindent \textbf{Mathematics Subject Classification: 05C31, 05C15}

\section{Introduction}
In this article, we consider only simple graphs of order at least one.

In 1912, Birkhoff~\cite{birk} introduced the \textit{chromatic polynomial} $P_G(q)$ of any graph $G$ as a tool for attacking the Four-Color Conjecture. 
Since then, the chromatic polynomial has become a central
object of study in graph theory due to its rich combinatorial
and algebraic properties~\cite{birk, birk2, dong1, dong0, Jackson2015, rea1, rea2}.

In particular, the roots of chromatic polynomials have been extensively studied. A complex number is called a \emph{chromatic root} if it is a zero of the chromatic polynomial of some graph. 
Since each chromatic polynomial is monic with integer coefficients, all chromatic roots are algebraic integers. Moreover,
the maximal real zero-free intervals for chromatic polynomials are precisely \(({-\infty},0)\), \((0,1)\), and \((1,32/27]\)~\cite{Jackson1993,Thomassen1997}, while Sokal proved that the set of chromatic roots is dense in the whole complex plane~\cite{Sokal2004}. 
These results lead naturally to the question of which complex numbers are chromatic roots, or equivalently, which algebraic integers are chromatic roots. 
According to Cameron, this question was raised by Wallace, and was discussed by Cameron and others during the 2008 programme on Combinatorics and Statistical Mechanics at the Isaac Newton Institute.

\begin{question}\label{ques1}
Characterize the algebraic integers that are chromatic roots.
\end{question}

Since every algebraic integer as a chromatic root must have all of its algebraic conjugates as chromatic roots, none of these conjugates can lie in the intervals \(({-\infty},0)\), \((0,1)\), or \((1,32/27]\). 
Moreover, several related questions were also posed during the same programme.

\begin{question}[\cite{Jackson2015}]\label{ques2}
Can a purely imaginary complex number be a chromatic root? In particular,
is $i=\sqrt{-1}$ a chromatic root?
\end{question} 

\begin{question}[\cite{Jackson2015}]\label{ques3}
Which roots of unity except \(-1\) are chromatic roots?
\end{question} 

\begin{conj}[\cite{Jackson2015}]\label{conj1}
If $\alpha$ is an algebraic integer, then $\alpha+p$ is a chromatic root for some positive integer $p$.
\end{conj} 

\begin{conj}[\cite{Jackson2015}]\label{conj2}
If $\alpha$ is a chromatic root, then $p\alpha$ is a chromatic root for each positive integer $p$.
\end{conj} 

Several partial results have been obtained on these problems and conjectures. In 2012, Bohn~\cite{Bohn2012Abstract} reported a result of Jackson showing that series-parallel graphs have no nonzero purely imaginary chromatic roots; 
Cameron and Morgan~\cite{CameronMorgan2017} proved
Conjecture~\ref{conj1} for quadratic integers,
Bohn~\cite{Bohn2014Bipartite} established it for cubic integers,  and
Delbourgo and Morgan~\cite{DelbourgoMorgan2019} developed a method
using bicliques to check individual quartic instances;
For Conjecture~\ref{conj2}, Bohn~\cite{Bohn2014Dense} showed that
the set of noninteger chromatic roots arising from clique--theta
graphs with a singleton end clique is closed under multiplication
by positive integers, and he also constructed a set of chromatic roots
that is dense in the complex plane and has the same closure property.

In this paper, we give a complete characterization of chromatic
roots, thereby resolving Problem~\ref{ques1}. As consequences,
we settle Problem~\ref{ques2} and confirm
Conjectures~\ref{conj1} and~\ref{conj2}.

\begin{theorem}\label{thm:main}
A complex number \(x\) is a chromatic root of a finite simple graph if and only if either
\begin{enumerate}
\item $x$ is a nonnegative integer, or
\item \(x\) is a noninteger algebraic integer and every real algebraic conjugate of \(x\) belongs to \((32/27,\infty)\).
\end{enumerate}
\end{theorem}

Then the following corollaries are direct.

\begin{corollary}\label{coro1}
A nonzero purely imaginary number is a chromatic root if and only if it is an algebraic integer with no real conjugates. In particular, \(\pm\ii\sqrt{m}\) are chromatic roots for all positive integers \(m\).
\end{corollary} 

\begin{corollary}\label{coro2}
Every root of unity except \(-1\) is a chromatic root.
\end{corollary}

\begin{corollary}\label{coro3}
For every algebraic integer \(\alpha\), the number \(\alpha+n\) is a chromatic root for all sufficiently large positive integers \(n\).
For every chromatic root \(\alpha\) and every positive integer \(n\), the number \(n\alpha\) is a chromatic root.
\end{corollary}

In Sections 2--5, we shall prove Theorem~\ref{thm:main} by constructing graphs obtained from replacing the edges incident with a fixed vertex of a complete graph by suitable two-terminal graphs. The construction of these two-terminal graphs involves joins, series and parallel compositions, and  iterated diamond constructions. 
The proofs of Corollaries are given in the last section.

\section{Two-terminal graphs}\label{sec:ratios}

A \emph{two-terminal graph} is a finite simple graph \(H\) with two distinguished, distinct vertices \(s,t\). For integers \(q\geq 2\), let \(A_H(q)\) and \(B_H(q)\) count extensions of prescribed colors on \(s,t\), with the prescribed colors equal and distinct, respectively. If \(s,t\) are nonadjacent, write \(H/st\) for the graph obtained by identifying them and suppressing parallel edges, and write \(H+st\) for the graph obtained by adding the terminal edge. Then
\begin{equation}\label{eq:conditional}
q A_H(q)=P_{H/st}(q),
\qquad
q(q-1)B_H(q)=P_{H+st}(q).
\end{equation}
Both right-hand sides have the indicated polynomial factors. Thus these counts extend to polynomials in \(q\). For the single-edge graph with the two ends as terminals, \(A_H=0\) and \(B_H=1\). For every sufficiently large positive integer \(q\), any prescribed pair of distinct terminal colors can be extended to a proper coloring of \(H\). Hence \(B_H\) is not identically zero. We therefore define the rational function
\[
R_H(q)=\frac{A_H(q)}{B_H(q)}\in\mathbb Q(q).
\]
Throughout the paper, identities involving coloring ratios are understood as identities of rational functions. Whenever a ratio is evaluated at a specific complex number \(z\), we require \(B_H(z)\neq0\).

The \emph{parallel composition} of two graphs with nonadjacent terminals identifies their corresponding terminals and keeps their interiors disjoint. Its ratio is \(R_{H_1}R_{H_2}\). Write \(H_1\parallel H_2\) for this graph and \(H^{\parallel n}\) for the parallel composition of \(n\) copies of \(H\). The \emph{series composition} identifies the second terminal of \(H_1\) with the first terminal of \(H_2\), leaving the other two terminals distinct. Write \(H_1\circ H_2\) for this graph. Its same-color and distinct-color counts are
\[
 A_1 A_2+(q-1)B_1 B_2
 \quad\text{and}\quad
 A_1 B_2+B_1 A_2+(q-2)B_1 B_2,
\]
respectively. In particular, the ratio obtained by putting two copies with ratio \(u\) in series is
\begin{equation}\label{eq:series}
S_q(u)=\frac{u^2+q-1}{2u+q-2}.
\end{equation}
In all compositions, copies are vertex-disjoint before the specified identifications.

For \(b\geq1\), let \(J_b\) be a \(K_b\) together with two nonadjacent terminals both adjacent to all vertices of the clique. Its ratio is
\begin{equation}\label{eq:clique-ratio}
C_b(q)=\frac{\fall{q-1}{b}}{\fall{q-2}{b}}
      =\frac{q-1}{q-b-1},
\qquad
\fall{q}{b}=q(q-1)\cdots(q-b+1).
\end{equation}
More generally, adding a disjoint \(K_c\) and joining each of its vertices to every vertex of \(H\), including both terminals, forms the join \(K_c\vee H\) and replaces the ratio by
\begin{equation}\label{eq:join-ratio}
C_c(q)R_H(q-c).
\end{equation}
Indeed, color the added clique first using colors that avoid the prescribed terminal colors. The two counts are multiplied by \(\fall{q-1}{c}\) and \(\fall{q-2}{c}\), respectively, while the old graph uses the remaining \(q-c\) colors.

For the path \(L_\ell\) of length \(\ell\) with its ends as terminals, write \(A_\ell,B_\ell,R_\ell\) for the corresponding functions. The total number of colorings with one terminal fixed is \((q-1)^\ell=A_\ell+(q-1)B_\ell\). Extending a path by one edge changes \(A_\ell-B_\ell\) to its negative, and \(A_1-B_1=-1\). Hence
\begin{equation}\label{eq:path-ratio}
 B_\ell(q)=\frac{(q-1)^\ell-(-1)^\ell}{q},
 \qquad
 R_\ell(q)=1+\frac{q}{(1-q)^\ell-1}.
\end{equation}

\begin{lemma}\label{lem:assembly}
Let \(H_1,\ldots,H_k\) have nonadjacent terminals. Take a clique on vertices \(u_1,\ldots,u_k\) and a further vertex \(v\). Identify the terminals of \(H_j\) with \(v,u_j\), using disjoint interiors. The resulting simple graph has chromatic polynomial
\begin{equation}\label{eq:assembly}
P_G(q)=\fall{q}{k}\left(\prod_{j=1}^k B_{H_j}(q)\right)
 \left(q+\sum_{j=1}^k\bigl(R_{H_j}(q)-1\bigr)\right).
\end{equation}
The equation is an identity of rational functions, with polynomial left-hand side.
\end{lemma}

\begin{figure}[htbp]
\centering
\setlength{\unitlength}{1.45pt}
\begin{picture}(128,87)
  \thicklines
  \put(16,9){\line(1,0){96}}
  \put(16,9){\line(3,4){48}}
  \put(112,9){\line(-3,4){48}}
  \thinlines
  \put(64,33){\line(0,1){40}}
  \put(64,33){\line(-2,-1){48}}
  \put(64,33){\line(2,-1){48}}
  \put(64,73){\circle*{4}}
  \put(16,9){\circle*{4}}
  \put(112,9){\circle*{4}}
  \put(64,33){\circle*{4}}
  \put(64,46){\circle*{2.4}}
  \put(64,60){\circle*{2.4}}
  \put(48,25){\circle*{2.4}}
  \put(32,17){\circle*{2.4}}
  \put(80,25){\circle*{2.4}}
  \put(96,17){\circle*{2.4}}
  \put(64,79){\makebox(0,0){\(u_1\)}}
  \put(8,4){\makebox(0,0){\(u_2\)}}
  \put(120,4){\makebox(0,0){\(u_3\)}}
  \put(64,25){\makebox(0,0){\(v\)}}
  \put(68,48){\makebox(0,0)[l]{\(H_1\)}}
  \put(42,28){\makebox(0,0)[r]{\(H_2\)}}
  \put(86,28){\makebox(0,0)[l]{\(H_3\)}}
\end{picture}
\caption{The clique assembly for \(k=3\). The thick edges form the terminal clique. The three two-terminal graphs are illustrated by paths, whose only shared vertex is \(v\).}
\label{fig:assembly}
\end{figure}
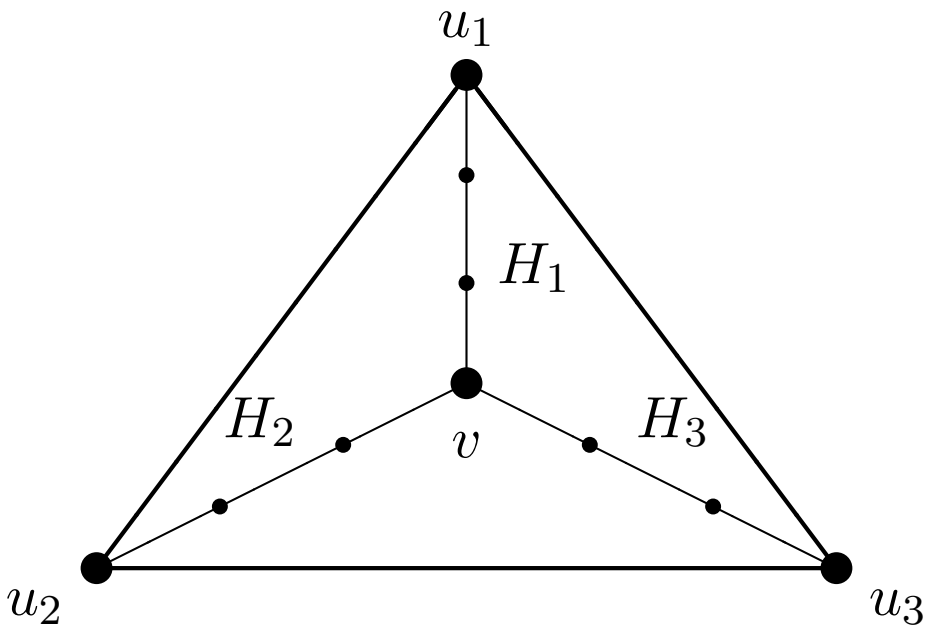

Figure~\ref{fig:assembly} illustrates the assembly with three clique vertices.

\begin{proof}
Fix a coloring of the clique. For each of the \(q-k\) colors of \(v\) outside the clique palette, all terminal pairs have distinct colors and contribute \(\prod_j B_{H_j}\). For the color of \(u_j\), the \(j\)-th pair has equal colors, multiplying that product by \(R_{H_j}\). Finally, the clique has \(\fall{q}{k}\) colorings. This proves the identity for all sufficiently large integers \(q\), and hence identically.
\end{proof}

\paragraph{From ratios to copies of graphs.}
Fix a candidate root \(x\) at which the distinct-color counts are nonzero. If \(m_H\) copies of a two-terminal graph \(H\) are assigned to distinct vertices of the terminal clique, then \(H\) contributes \(m_H(R_H(x)-1)\) to the sum in \eqref{eq:assembly}. The clique has \(\sum_H m_H\) vertices and the copies meet at the apex \(v\). Thus the identity
\[
  -x=\sum_H m_H\bigl(R_H(x)-1\bigr),
  \qquad m_H\in\Z_{\ge0},
\]
specifies a particular finite graph with chromatic root \(x\). Parallel composition has a different role. It places copies between the same pair of terminals, so their ratios multiply. The proof uses series and parallel compositions to generate ratios, then uses the clique assembly to add their contributions.

\paragraph{Examples:} An explicit family with paths of lengths two and four.

For \(a\geq0\) and \(b\geq1\), take a clique on \(a+b\) vertices and an apex \(v\). Join \(v\) to \(a\) of the clique vertices by paths of length two and to the remaining \(b\) vertices by paths of length four, with pairwise disjoint path interiors. Write \(G_{a,b}\) for the resulting graph and put \(u=(q-1)^2\). By \eqref{eq:path-ratio} and \eqref{eq:assembly},
\begin{equation}\label{eq:two-and-four}
 P_{G_{a,b}}(q)=\fall{q}{a+b}B_2(q)^a B_4(q)^{b-1}
 \bigl(u^2+au+a+b-1\bigr).
\end{equation}
Indeed, each path contributes \(1/B_\ell(q)\) to the sum in \eqref{eq:assembly}, and \(qB_4(q)=u^2-1\) and \(B_4(q)/B_2(q)=u+1\). For \(m\geq1\), take
\[
 a=2(m-1),\qquad b=m^2+4.
\]
The last factor of \eqref{eq:two-and-four} is
\[
 u^2+2(m-1)u+(m+1)^2
   =(q^2+m)\bigl((q-2)^2+m\bigr).
\]
Thus \(G_{2(m-1),m^2+4}\) has chromatic roots \(\pm\ii\sqrt m\). For \(m=1\) the construction is the 21-vertex graph with five paths of length four from an apex to a \(K_5\).

\section{Constructing a two-terminal graph for each conjugate}\label{sec:large}

Let \(x\) be a noninteger algebraic integer satisfying Theorem~\ref{thm:main}\textup{(ii)}. Put \(K=\Q(x)\), of degree \(d\), and let \(z\) range over the conjugates of \(x\). None of these conjugates is rational. Throughout the construction, whenever either conditional count of a graph with nonadjacent terminals vanishes at a conjugate \(z\), equation \eqref{eq:conditional} yields a witness graph by identifying the terminals or adding the terminal edge. Its chromatic polynomial vanishes at \(x\) as well, by conjugacy. In the remaining argument the conditional counts at the graphs under consideration are nonzero.

For a two-terminal graph \(H\) define
\[
 \mathfrak D(H)=(H\circ H)^{\parallel 2},
 \qquad
 R_{\mathfrak D(H)}(q)=S_q(R_H(q))^2.
\]
In this operation the four copies of \(H\) occupy the sides of a diamond, with the opposite vertices as the new terminals. In particular, \(\mathfrak D(K_2)\) is a four-cycle with opposite terminals. We will use this iteration near the threshold \(32/27\), in the same series--parallel framework as Bencs, Huijben, and Regts~\cite{BencsHuijbenRegts2023}.

We use the following elementary observation twice. For \(a\in\Ccal\setminus\{0\}\) and real \(\theta\) with \(\e^{\ii\theta}\ne\pm1\), the sequence \(\operatorname{Re}(a\e^{\ii n\theta})\) has Cesàro mean zero and mean square tending to \(|a|^2/2\), by summing geometric series. Since it is bounded, its positive and negative parts each have positive lower mean. In particular, it has infinitely many positive and negative values bounded away from zero.

\begin{lemma}\label{lem:expansion}
The constructions in Table~\ref{tab:constructions} yield, for every conjugate \(z\), a two-terminal graph \(U_z\) with nonadjacent terminals and \(\lvert R_{U_z}(z)\rvert>1\), unless a witness graph has already been obtained from a zero conditional count.
\end{lemma}

\begin{table}[H]
	\centering
	\small
	\renewcommand{\arraystretch}{1.28}
	\begin{tabular}{@{}p{.24\linewidth}p{.69\linewidth}@{}}
		\hline
		Conjugate \(z\) & Initial graph construction \\
		\hline
		Nonreal \(z\) & Join a clique \(K_c\) to \(N\) parallel copies of a path \(L_\ell\). \\
		Real \(z>2\) & Use \(J_{\lceil z\rceil-1}\), with a clique of common neighbors between the two terminals. \\
		Real \(32/27<z<2\) & Iterate the diamond operation from \(K_2\). A final series composition, or a change of the starting graph to \(J_b^{\parallel 2}\), handles the crossing of the threshold in the ratio. \\
		\hline
	\end{tabular}
	\caption{The three graph constructions used to obtain a ratio of modulus greater than one at a designated conjugate.}
	\label{tab:constructions}
\end{table}

\begin{proof}
\emph{Nonreal conjugates.}
Choose a positive integer \(c\) so that \(y=z-c\) satisfies \(|1-y|>1\), and write \(1-y=r\e^{\ii\theta}\). For the path \(L_\ell\), equation \eqref{eq:path-ratio} gives
\[
 R_\ell(y)-1=y r^{-\ell}\e^{-\ii\ell\theta}+O(r^{-2\ell}).
\]
The observation above gives arbitrarily large \(\ell\) at which the real part of the first term is at least a fixed positive constant times \(r^{-\ell}\). Fix such an \(\ell\ge2\) with \(|R_\ell(y)|>1\). Take \(U_z=K_c\vee L_\ell^{\parallel N}\), with the old path terminals. By \eqref{eq:join-ratio}, its ratio at \(z\) is \(C_c(z)R_\ell(y)^N\). This has modulus greater than one for sufficiently large \(N\).

\emph{Real conjugates above \(2\).}
Take \(U_z=J_{\lceil z\rceil-1}\). In \eqref{eq:clique-ratio} the numerator exceeds one, and the denominator has absolute value strictly between zero and one.

\emph{Real conjugates between \(32/27\) and \(2\).}
Let \(D_0=K_2\) with both ends as terminals, and let \(D_{j+1}=\mathfrak D(D_j)\). Write \(u_j=R_{D_j}(z)\) and \(h=(2-z)/2\). Then \(u_0=0\), \(u_{j+1}=F(u_j)\) for \(F(u)=S_z(u)^2\), and \(D_j\) has nonadjacent terminals for \(j\ge1\). If \(u_j=h\), the graph \(D_j\circ D_j\) has zero distinct-color count, because that count is \(B_{D_j}(z)^2(2u_j+z-2)\). Adding the terminal edge then gives a witness.

On \([0,h)\), \(F\) is continuous and strictly increasing. For \(w=\sqrt u\) in this range,
\[
 u^2+z-1-w(2-z-2u)
  =(w+1)(w^3+w^2-w+z-1)>0.
\]
The cubic factor has minimum \(z-32/27>0\) on \([0,\infty)\), attained at \(w=1/3\). Hence \(F(u)>u\) on \([0,h)\). The iterates must exceed \(h\) in finitely many steps, since otherwise their increasing limit would be a fixed point below \(h\) or would equal the pole \(h\), where \(F\) tends to \(+\infty\).

Let \(j\) be the first index with \(u_j>h\). If \(u_j\ne1\), take \(U_z=D_j\circ D_j\). Its ratio is
\[
 S_z(u_j)=1+\frac{(u_j-1)^2}{2u_j+z-2}>1.
\]
If \(u_j=1\), instead start the same diamond iteration from \(D'_0=J_b^{\parallel 2}\). Its ratio at \(z\) is \(C_b(z)^2\), positive and tending to zero as \(b\to\infty\). For sufficiently large \(b\), continuity keeps the first \(j\) inputs to \(F\) below \(h\), and strict monotonicity gives \(R_{D'_j}(z)>R_{D_j}(z)=1\). In this case take \(U_z=D'_j\).
\end{proof}

\section{Parallel powers of the designated graphs}\label{sec:cone}

Choose a set \(Z\) of conjugates consisting of the \(r\) real conjugates and one from each of the \(s\) nonreal pairs, so \(d=r+2s\). We first fix one graph \(W_z\) for each \(z\in Z\). Each \(W_z\) is obtained by putting the graph \(U_z\) from Lemma~\ref{lem:expansion} and a common-neighbor clique into the following parallel construction.

\begin{lemma}\label{lem:wrapped}
For every \(z\in Z\) there is a graph
\[
 W_z=U_z^{\parallel 2M}\parallel J_b
\]
such that \(|R_{W_z}(z)|>1\), the values \(R_{W_z}(w)\) at real \(w\in Z\) are negative, and the values at nonreal \(w\in Z\) are nonreal. Moreover, the numbers \(|R_{W_z}(w)|\) for \(w\in Z\) are pairwise distinct.
\end{lemma}

\begin{proof}
Choose a finite set of more than \(s+2\binom{|Z|}{2}\) distinct positive integers \(b\) with \(b+1\) larger than every real conjugate. Take \(M\) large enough that \(|R_{U_z}(z)^{2M}C_b(z)|>1\) for every candidate \(b\). At any real \(w\in Z\), the even parallel power is positive, and \(C_b(w)<0\). For a fixed \(M\), the possible ratios at \(w\) have the form
\[
 R_{W_z}(w)=\frac{a_w}{w-b-1},
 \qquad
 a_w=R_{U_z}(w)^{2M}(w-1)\ne0.
\]

For each nonreal \(w\), at most one real \(b\) gives a real ratio. Indeed, the imaginary part of \(a_w(\overline w-b-1)\) is affine in \(b\), and if its slope is zero its constant term is nonzero. For distinct \(w,w'\in Z\), equality of moduli requires
\[
 |a_w|^2|w'-b-1|^2=|a_{w'}|^2|w-b-1|^2.
\]
This is a polynomial equation of degree at most two in the real variable \(b\), and it is not an identity. If it were, comparison of leading coefficients would give \(|a_w|^2=|a_{w'}|^2\), and the remaining coefficients would then give \(\operatorname{Re}w=\operatorname{Re}w'\) and \(|\operatorname{Im}w|=|\operatorname{Im}w'|\). This would put \(w,w'\) in the same conjugate pair or make them equal, contrary to the choice of \(Z\). At most two candidates are therefore excluded by a pair. A \(b\) meeting all the requirements remains.
\end{proof}

We now use only the parallel powers of the fixed graphs \(W_z\). An element of \(K\) is represented by its coordinates at the embeddings indexed by \(Z\). The real span of these coordinates is \(V=K\otimes_{\Q}\R\), identified with \(\R^r\times\Ccal^s\). In fact, the full list of \(d\) conjugates gives the invertible Vandermonde matrix for \(1,x,\ldots,x^{d-1}\), and the coordinates at the omitted embeddings are recovered by complex conjugation. Define
\[
 \mathcal D=\{R_{W_z^{\parallel n}}(x)-1:z\in Z,\ n\ge1\}\subseteq V.
\]

\begin{lemma}\label{lem:cone}
Some finite subset \(D_*\) of \(\mathcal D\) generates \(V\) by nonnegative real linear combinations.
\end{lemma}

\begin{proof}
Let \(\lambda\) be a nonzero real linear functional on \(V\). It is a sum of real-coordinate terms \(a_w\sigma_w(\,\cdot\,)\) and complex-coordinate terms \(\operatorname{Re}(a_w\sigma_w(\,\cdot\,))\), where \(\sigma_w(x)=w\) and \(a_w\) is real in a real-coordinate term. Choose \(z\in Z\) with \(a_z\ne0\), and use the already fixed graph \(W_z\). Among coordinates with nonzero coefficient, there is a unique \(w_*\) at which the modulus of its ratio is largest, by Lemma~\ref{lem:wrapped}. Write \(\rho=|R_{W_z}(w_*)|>1\), using \(|R_{W_z}(z)|>1\).

In \(\rho^{-n}\lambda(R_{W_z^{\parallel n}}(x)-1)\), all contributions other than the one at \(w_*\) tend to zero. If \(w_*\) is real, the leading term is \(a_{w_*}(-1)^n\), since its ratio is negative. If \(w_*\) is nonreal, write \(R_{W_z}(w_*)/\rho=\e^{\ii\theta}\). The leading term is \(\operatorname{Re}(a_{w_*}\e^{\ii n\theta})\), with \(\e^{\ii\theta}\ne\pm1\). In either case the leading term has negative values bounded away from zero for arbitrarily large \(n\). Hence \(\lambda\) is negative on a member of \(\mathcal D\).

The strict inequalities \(\lambda(e)<0\), for \(e\in\mathcal D\), give an open cover of the unit sphere of the dual space. Take a finite subcover, corresponding to a finite subset \(D_*\) of \(\mathcal D\). If its convex hull did not contain the origin in its interior, a nonzero real linear functional would be nonnegative on \(D_*\) by separation. Thus the origin is in the interior, and the nonnegative real linear combinations of \(D_*\) fill \(V\).
\end{proof}

\section{Choosing the copies for the final graph}\label{sec:integer}

\subsection{A signed list from length-two paths}

The graph \(J_1\) is a length-two path. Put \(y=x-2\) and \(t=y^{-1}\), so that \(R_{J_1}(x)=1+t\). For \(1\le n\le d\) write
\[
 s_n=R_{J_1^{\parallel n}}(x)-1=(1+t)^n-1.
\]
The binomial identity
\[
 t^j=\sum_{n=1}^j(-1)^{j-n}\binom{j}{n}s_n
 \qquad(1\le j\le d)
\]
expresses each of the first \(d\) inverse powers of \(y\) as an integer linear combination of the contributions of these graphs. If the minimal polynomial of \(y\) is \(Y^d+a_{d-1}Y^{d-1}+\cdots+a_0\), dividing its equation at \(y\) by \(y^d\) and \(y^{d-1}\) gives
\[
 1=-a_{d-1}t-\cdots-a_0 t^d,\qquad
 y=-a_{d-1}-a_{d-2}t-\cdots-a_0 t^{d-1}.
\]
Consequently, \(-x=-y-2\) is an integer linear combination of \(s_1,\ldots,s_d\). These coefficients give a signed list of copies of the graphs \(J_1^{\parallel n}\).

\subsection{Removing the negative multiplicities}

Suppose the signed list assigns negative multiplicity to \(s_n\). By Lemma~\ref{lem:cone}, \(-s_n\) is a nonnegative real linear combination of the contributions of finitely many parallel powers of the \(W_z\). A representation of minimal support uses linearly independent vectors: if there is a dependence, the coefficients can be adjusted along it until a positive coefficient first reaches zero. In the power basis of \(K\), the contributing vectors and \(-s_n\) have rational coordinates. The solution on an independent support therefore has nonnegative rational coefficients.

Clearing denominators yields a relation
\[
 L s_n+\sum_{z,m} b_{z,m}\bigl(R_{W_z^{\parallel m}}(x)-1\bigr)=0,
 \qquad L\in\Z_{>0},\quad b_{z,m}\in\Z_{\ge0}.
\]
It describes a list consisting of \(L\) copies of \(J_1^{\parallel n}\) and \(b_{z,m}\) copies of \(W_z^{\parallel m}\). Adding enough copies of this list raises the coefficient of \(s_n\) to a nonnegative integer while keeping the sum equal to \(-x\). Every other coefficient can only increase. After correcting the finitely many negative coefficients, we have an ordinary list of two-terminal graphs with total contribution \(-x\).

\subsection{Assembling the witness graph}

Take a clique with one vertex for each entry in the list, and add an apex \(v\). Attach each entry between \(v\) and its own clique vertex as in Lemma~\ref{lem:assembly}. The last factor of \eqref{eq:assembly} vanishes at \(x\), so this finite simple graph has chromatic root \(x\).

This proves sufficiency in Theorem~\ref{thm:main}. For necessity, any chromatic root is an algebraic integer and all its conjugates are chromatic roots. The three real zero-free intervals exclude every real conjugate at or below \(32/27\), apart from \(0\) and \(1\). Neither integer can be a conjugate of a noninteger algebraic integer. Also, \(k\) is a root of \(P_{K_{k+1}}\) for every integer \(k\geq0\). \cite{Jackson1993,Thomassen1997}

\subsection{An exact construction from a minimal polynomial}

The proof yields a terminating construction given a monic irreducible \(f\in\Z[X]\) of degree \(d\ge2\) satisfying the criterion. Work in \(\Q[X]/(f)\), with \(x\) represented by \(X\). All conditional counts and ratios can be evaluated in this field. Comparisons used to select parameters, such as \(|R_H(z)|>1\), are exact comparisons of real algebraic numbers at specified conjugates. Before evaluating any coloring ratio, compute the corresponding conditional counts. If \(H\) has nonadjacent terminals and \(A_H(z)=0\) or \(B_H(z)=0\) at a conjugate \(z\) of \(x\), return \(H/st\) or \(H+st\), respectively. If the terminals are adjacent, then \(A_H\equiv0\), and \(H\) itself is a witness whenever \(B_H(z)=0\).

\begin{enumerate}
\item Choose each \(U_z\) from Table~\ref{tab:constructions}. Choose \(W_z=U_z^{\parallel 2M}\parallel J_b\) by the finite selection in Lemma~\ref{lem:wrapped}.
\item Compute the signed integer list supported on \(J_1^{\parallel 1},\ldots,J_1^{\parallel d}\). For increasing \(N=1,2,\ldots\), form \(W_z^{\parallel m}\) for \(z\in Z\) and \(1\le m\le N\). For each index \(n\) whose signed multiplicity \(c_n\) is negative, seek a nonnegative rational linear combination of the recorded contributions equal to \(-s_n\). This is tested by exact linear algebra on linearly independent subsets of at most \(d\) recorded vectors. Lemma~\ref{lem:cone} and the minimal-support argument guarantee success for finite \(N\).
\item Clear denominators, correct the list, and assemble the graph at a clique. The equality between the sum of its contributions and \(-X\) in \(\Q[X]/(f)\) is an exact certificate of vanishing.
\end{enumerate}

\subsection{A path-bundle graph read from polynomial coefficients}\label{sec:path-bundles}

For integers \(N\geq2\) and \(1\leq j<N\), let \(B_{N,j}\) consist of internally disjoint paths of lengths \(N-j+1,\ldots,N\) with common terminals. Put \(t=1-q\). Applying \eqref{eq:path-ratio} to the consecutive path lengths gives the telescoping product
\[
 R_{B_{N,j}}(q)
 =\prod_{\ell=N-j+1}^{N} t\,\frac{t^{\ell-1}-1}{t^\ell-1}
 =\frac{t^j(t^{N-j}-1)}{t^N-1}.
\]
It follows that \(R_{B_{N,j}}(q)-1=q(1+t+\cdots+t^{j-1})/(t^N-1)\). For nonnegative integers \(n_1,\ldots,n_{N-1}\), assemble \(n_j\) copies of \(B_{N,j}\) at a clique as in Lemma~\ref{lem:assembly}. Define
\begin{equation}\label{eq:consecutive-bundle-factor}
 Q(T)=T^N-1+\sum_{j=1}^{N-1}n_j(1+T+\cdots+T^{j-1}).
\end{equation}
The last factor in \eqref{eq:assembly} is \(qQ(1-q)/((1-q)^N-1)\). Thus if \(Q(\xi)=0\) and \(|\xi|>1\), the assembled graph has chromatic root \(1-\xi\). The distinct-color counts are nonzero there because every path has length at least two and \(|\xi|>1\).

In particular, if an integer polynomial \(C(T)=\sum_{k=0}^{N-2}c_k T^k\) has \(c_0\geq c_1\geq\cdots\geq c_{N-2}\geq0\), take
\[
 c_{N-1}=0,\qquad n_j=c_{j-1}-c_j\quad (1\leq j<N).
\]
Then \(Q(T)=T^N-1+C(T)\). The graph has a clique of order \(c_0\), an apex, and consecutive path bundles whose multiplicities are the successive differences of the coefficients.

\paragraph{Obtaining the coefficients from a minimal polynomial.}
Let \(x\) be an algebraic integer with no real conjugates and degree \(2r\). Choose a nonnegative integer \(c\) so that each conjugate of \(\xi=1+c-x\) has positive real part and modulus greater than \(4r\). Let \(f\) be the monic minimal polynomial of \(\xi\). We construct \(Q\) of the form \eqref{eq:consecutive-bundle-factor} divisible by \(f\).

Set \(s=1/(2r)\). For each conjugate \(\xi_j\) in the upper half-plane, put \(\rho_j=|\xi_j|\) and take \(m_j\) to be an integer nearest to \(\pi/\arg\xi_j\). The angle of \(\xi_j^{m_j}\) differs from \(\pi\) by less than \(\pi/4\) before reduction modulo \(2\pi\). In particular,
\[
 \rho_j^{m_j}\leq -2\operatorname{Re}(\xi_j^{m_j})\leq 2\rho_j^{m_j}.
\]
The polynomial
\[
 H_j(T)=
 \bigl(\rho_j^{2m_j}-2\operatorname{Re}(\xi_j^{m_j})T^{m_j}+T^{2m_j}\bigr)
 \sum_{\ell=0}^{m_j-1}(sT)^\ell
\]
vanishes at \(\xi_j\) and \(\overline{\xi_j}\). Its coefficients are positive, with each at most \(s\) times the preceding coefficient. Within each of its three blocks of coefficients the ratio is \(s\). The ratios at block boundaries are at most \(2s/(s\rho_j)^{m_j}<s\).

The coefficients \(h_k\) of \(H=\prod_{j=1}^r H_j\) satisfy \(0<h_{k+1}\leq rs h_k=h_k/2\). Indeed, in each product term contributing to \(h_{k+1}\) lower one positive index by one. The term is at most \(s\) times the resulting product term of degree \(k\), and each such term arises at most \(r\) times. Also \(H\) is divisible by \(f\) in \(\R[T]\), since it vanishes at all the roots of \(f\).

Write \(D=\deg H\), set \(N=D+2\), and let \(U\) be the remainder of \(-T^N\) on division by \(f\). Since \(f\) is monic over \(\Z\), \(U\) has integer coefficients. Choose a positive integer \(A\) and round the coefficients of \(AH/f\) down to integers, obtaining \(V\in\Z[T]\). Each coefficient of \(fV-AH\) has absolute value at most the sum of the absolute coefficients of \(f\). Consequently, if \(A\) is sufficiently large, the coefficients of
\[
 C(T)=1+U(T)+f(T)V(T)
\]
are strictly positive and decreasing through degree \(D\). More explicitly, put \(h_{D+1}=0\) and choose \(A\) so that \(A\min_{0\leq k\leq D}(h_k-h_{k+1})\) exceeds twice the sum of the absolute coefficients of \(f\) and \(1+U\). This yields the required multiple \(Q(T)=T^N-1+C(T)\) of \(f\). One can also find a suitable \(C\) using integer arithmetic alone by enumerating decreasing positive integer coefficient lists of length \(D+1\), in order of their sum, and testing divisibility by \(f\).

Read off the path-bundle multiplicities from \(C\) and assemble the graph. It has root \(1-\xi=x-c\). Joining the whole graph to \(K_c\) gives root \(x\), since \(P_{K_c\vee G}(q)=\fall{q}{c}P_G(q-c)\). Here \(c=0\) means that the final join is omitted.

\begin{example}[A quartic example]
Take \(x=\ii\sqrt{20+\sqrt3}\). With \(t=1-x\), one can use the multiple
\[
 Q(T)=(T+4)\bigl((1-T)^4+40(1-T)^2+397\bigr)
 =T^5+30T^3+100T^2+102T+1752 .
\]
Take a clique on \(1753\) vertices and an apex. At \(1651\) clique vertices use a single path of length five. At groups of \(2\), \(70\), and \(30\) vertices use bundles of lengths \(4,5\), \(3,4,5\), and \(2,3,4,5\), respectively. The same graph realizes all four roots \(\pm\ii\sqrt{20\pm\sqrt3}\).
\end{example}

\section{Proofs of the corollaries}\label{sec:consequences}

\begin{proof}[Proof of Corollary~\ref{coro1}]
Every chromatic root is an algebraic integer. For a nonzero purely imaginary algebraic integer \(\alpha\), complex conjugation sends \(\alpha\) to \(-\alpha\) and preserves \(\Q(\alpha)\). Thus the conjugates of \(\alpha\) occur in opposite pairs. If any is real, one of the pair is negative and is excluded by the real zero-free interval \(({-\infty},0)\). If there are no real conjugates, the path-bundle construction in Section~\ref{sec:path-bundles} gives a witness.
\end{proof}

\begin{proof}[Proof of Corollary~\ref{coro2}]
The conjugates of a primitive \(n\)-th root of unity have order \(n\), and hence all are nonreal if \(n\geq3\). Apply Theorem~\ref{thm:main}. The remaining orders give \(1\), a root of \(P_{K_2}\), and \(-1\), which is excluded.
\end{proof}

\begin{proof}[Proof of Corollary~\ref{coro3}]
For translation, if \(\alpha\) is noninteger, translation by an integer preserves nonintegrality and moves all real conjugates above \(32/27\) for sufficiently large \(n\). An integer \(\alpha\) can be translated to a nonnegative integer. For scaling, a noninteger chromatic root is an algebraic integer and all its real conjugates exceed \(32/27\). Since \(\Q(n\alpha)=\Q(\alpha)\), the real conjugates of \(n\alpha\) are exactly \(n\) times the real conjugates of \(\alpha\). They preserve the strict bound, and \(n\alpha\) remains noninteger. Nonnegative integer roots are also closed under this operation.
\end{proof}

\medskip
\noindent\textbf{Declaration on the use of AI:}
During the preparation of this work, the authors used AI systems to assist in exploring potential approaches to the proof of Theorem~\ref{thm:main}. All AI-generated suggestions were
verified and refined by the authors, who take full responsibility for the correctness and originality of the paper.

\noindent {\bf Data availability statement}:  Not applicable.

\end{document}